\documentclass[11pt,a4paper]{article}
\usepackage[margin=3cm,footskip=30pt]{geometry}
\usepackage[T1]{fontenc}
\usepackage{lmodern}
\usepackage{amsmath,amsthm,amssymb,mathtools}
\usepackage{microtype}
\usepackage{indentfirst,enumitem,needspace,etoolbox}
\usepackage{tikz}
\usepackage{hyperref}
\usepackage{bookmark}
\usepackage[all]{hypcap}
\hypersetup{
  colorlinks=true,linkcolor=blue,citecolor=red,urlcolor=blue,
  bookmarksnumbered=true
}

\makeatletter
\renewcommand{\section}{\@startsection{section}{1}{\z@}%
  {2.46ex plus .6ex minus .2ex}{1.2ex plus .2ex}%
  {\normalfont\large\bfseries\centering}}
\renewcommand{\subsection}{\@startsection{subsection}{2}{\z@}%
  {2ex plus .5ex minus .2ex}{.8ex plus .2ex}%
  {\normalfont\normalsize\bfseries}}
\makeatother
\renewenvironment{abstract}{%
  \vspace{-6pt}%
  \begin{center}\normalfont\bfseries\abstractname\vspace{-5pt}\end{center}%
  \begin{list}{}{%
    \setlength{\leftmargin}{36pt}\setlength{\rightmargin}{36pt}%
    \setlength{\listparindent}{1.5em}\setlength{\itemindent}{1.5em}%
    \setlength{\parsep}{0pt}\setlength{\topsep}{0pt}}%
  \item\relax\normalfont
}{\end{list}\vspace{3.2pt}}
\newcommand{\keywords}[1]{\par\smallskip\noindent\textbf{Keywords.} #1\par}
\newcommand{\msc}[1]{\par\noindent\textbf{Mathematics Subject Classification.} #1\par}

\theoremstyle{plain}
\newtheorem{theorem}{Theorem}[section]
\newtheorem{lemma}[theorem]{Lemma}

\newtheorem{observation}[theorem]{Observation}

\newtheorem{claim}[theorem]{Claim}
\theoremstyle{definition}
\newtheorem{definition}[theorem]{Definition}

\theoremstyle{remark}

\newenvironment{theoremproof}[1]
  {\par\medskip\noindent\emph{Proof of Theorem~\ref{#1}.}\enspace\ignorespaces}{\par}

\setlist[enumerate,1]{wide=17pt,nosep,label=(\roman*),ref=\roman*,
  font=\normalfont,labelsep=.333em}
\newcommand{\partref}[1]{\textup{(\ref{#1})}}
\apptocmd{\thebibliography}{%
  \setlength{\itemsep}{1pt plus .5pt minus .7pt}%
  \setlength{\parsep}{0pt}\setlength{\parskip}{0pt}}{}{}

\newcommand{\forw}[1]{\overset{\rightarrow}{#1}}
\newcommand{\back}[1]{\overset{\leftarrow}{#1}}
\newcommand{\Y}[1]{Y(#1)}
\newcommand{\X}[1]{X(#1)}
\newcommand{\pos}[1]{(#1)_+}
\title{Cycles through one part of a\\highly connected bipartite graph}
\newcommand{\AuthorName}{Yunshu Gao}
\newcommand{\AuthorAffiliation}{School of Mathematics and Statistics, Ningxia University, Yinchuan, 750021, China}
\newcommand{\AuthorEmail}{gysh2004@gmail.com}
\author{\AuthorName\thanks{\AuthorAffiliation.\quad E-mail: \AuthorEmail.}}
\date{}
\hypersetup{pdftitle={Cycles through one part of a highly connected bipartite graph}}
\begin{document}
\maketitle
\vspace{-2.6em}
\begin{abstract}
Let $G$ be a $k$-connected bipartite graph with bipartition $(X,Y)$,
where $k\ge3$ and every vertex of $X$ has degree at least $\delta\ge|X|$.
We prove that if no cycle of $G$ contains all the vertices of $X$, then
$|Y|\ge(k+1)\delta-k^2$, and we characterise the graphs for which equality holds.
This answers both parts of Question~5.2 posed by Kostochka, Lavrov, Luo and
Zirlin [\emph{J. Graph Theory} 99, 2022].
\msc{05C38, 05C35, 05C40.}
\end{abstract}

\section{Introduction}\label{sec:intro}
All graphs are finite and simple. Let $G$ be a bipartite graph with bipartition $(X,Y)$, where $|X|=n$
and $|Y|=m$. For $v\in V(G)$, let $N(v)$ be the neighbourhood of $v$
in $G$ and let $d(v)=|N(v)|$. Suppose that $d(v)\ge\delta$ for every
$v\in X$, where $\delta\ge n$ is an integer. A cycle of $G$ contains
all the vertices of $X$ if and only if it has length $2n$.

Jackson~\cite{J} conjectured that if $G$ is $2$-connected and
$m\le3\delta-5$, then $G$ contains a $2n$-cycle. Kostochka, Luo and
Zirlin~\cite{KLZ} proved this conjecture. Kostochka, Lavrov, Luo and
Zirlin~\cite{K} proved that $m\le4\delta-10$ suffices if $G$ is
$3$-connected. For $k\ge4$, they asked whether $k$-connectivity and
$m<(k+1)\delta-k^2$ guarantee a $2n$-cycle in $G$.

For $k\ge3$, let $\mathcal G_k(n,\delta)$ consist of the $k$-connected
graphs in the following construction of Kostochka et al.~\cite{K}.
Partition $X$ into nonempty sets $X_0,\ldots,X_k$ and $Y$ into
$T,Y_0,\ldots,Y_k$, where $|T|=k$ and $|Y_i|=\delta-k$ for $0\le i\le k$.
Let $N(v)=T\cup Y_i$ for $v\in X_i$. Since $\delta\ge n\ge k+1$, each
$Y_i$ contains a vertex of degree $|X_i|$, so $k$-connectivity requires
$|X_i|\ge k$. Conversely, if $|X_i|\ge k$ for all $i$, deleting fewer
than $k$ vertices leaves a vertex of $T$ and a vertex of each $X_i$,
so the remaining graph is connected. Deleting $T$ from a cycle meeting
$T$ leaves at most $k$ paths. Thus no cycle meets all $k+1$ components
$G[X_i\cup Y_i]$ of $G-T$. Hence $G$ has no $2n$-cycle and
$m=k+(k+1)(\delta-k)=(k+1)\delta-k^2$.

Kostochka et al.~\cite{K} also asked whether, for $k\ge3$, every
$k$-connected $G$ with $m=(k+1)\delta-k^2$ and no $2n$-cycle belongs
to $\mathcal G_k(n,\delta)$. We answer both questions affirmatively.

\begin{theorem}\label{thm:main}
Let $k,n,m$ and $\delta$ be integers with $k\ge3$ and $\delta\ge n$.
Let $G$ be a $k$-connected bipartite graph with bipartition $(X,Y)$,
where $|X|=n$ and $|Y|=m$. Suppose that $d(v)\ge\delta$ for every $v\in X$.
If $m\le(k+1)\delta-k^2$, then $G$ contains a $2n$-cycle unless
$G\in\mathcal G_k(n,\delta)$.
\end{theorem}

The bound is sharp for $n\ge k(k+1)$. If $n<k(k+1)$, then $\mathcal G_k(n,\delta)=\varnothing$.

\noindent\emph{Proof sketch.}
Suppose that $m\le(k+1)\delta-k^2$ and $G$ has no $2n$-cycle. Let $C$
be a longest cycle of $G$ and $x\in X\setminus V(C)$. An \emph{$(x,C)$-fan}
is the union of paths from $x$ to distinct vertices of $C$, pairwise
disjoint except for $x$ and internally disjoint from $C$. We choose $C,x$
and an $(x,C)$-fan $F$ as in Section~\ref{sec:fan}. In particular, the number
$t$ of paths in $F$ is maximum, so $t\ge k$ by $k$-connectivity.

Orient $C$ and let $u_1,\ldots,u_t$ be the ends of $F$ on $C$ in cyclic order.
Let $a_i$ be the first vertex of $X$ strictly after $u_i$ on $C$. Give label
$i$ to each neighbour of $a_i$ on $C$ and to each vertex of $X$ having a
common neighbour with $a_i$ outside $C$. For $y\in Y\cap V(C)$, let $B_y^*$
consist of the labels at $y$ or its successor on $C$.

Let $\lambda^*$ be the sum of $|B_y^*|-1$ over all $y$ with $B_y^*\ne\varnothing$.
Draw $C$ on a circle and place $\xi_i$ immediately before $a_i$. For
$|B_y^*|\ge2$, draw the chords $y\xi_i$, $i\in B_y^*$. If chords at $c,e$
cross, we can join their predecessors on $C$ by a path containing more
vertices of $X$ than $C$ does. Counting the neighbours of the ends of
such paths on and outside $C$ gives an upper bound on $\lambda^*$. If
$t>k$, the lower bound on $\lambda^*$ obtained by counting labels on $C$
exceeds this upper bound. Thus $t=k$.

On the segment $C_i$ from $a_i$ up to but excluding $a_{i+1}$, the
\emph{rank} of a label is its position in the order $i,i-1,\ldots,i+1$
modulo $k$. Suppose that the greatest rank at $v$ exceeds the least rank
at the next labelled vertex $w$ on $C_i$. Choose such a pair minimising
the number $d$ of vertices of $X$ strictly between $v$ and $w$. We show
that $d\ge1$. Let $P$ be the subpath from the first to the last of these
$d$ vertices. The labels at $v,w$ yield a cycle $Z$ disjoint from $P$
with $|X\cap V(Z\cup P)|>|X\cap V(C)|$. Some $z\in X\cap V(P)$ has at
most $2k+1$ neighbours on $Z$, and at most $k$ if $d=1$. As $z$ is
unlabelled, no neighbour of $z$ outside $C$ is adjacent to any $a_i$.
Counting these neighbours and the unlabelled vertices of $C$ contradicts
the upper bound on $\lambda^*$. Comparing the labels for the two orientations
of $C$ then determines the common neighbourhood of the vertices of $X$
between each pair of successive ends of $F$.

\section{A longest cycle and a fan}\label{sec:fan}
For $H\subseteq G$, let $\X H=X\cap V(H)$, $\Y H=Y\cap V(H)$ and
$d(v,H)=|N(v)\cap V(H)|$. Write $uRv$ for the $(u,v)$-subpath of a
path $R$. On an oriented path or cycle $H$, write $u\forw H v$ and
$u\back H v$ for the subpaths from $u$ to $v$ along and against the
orientation, respectively, when defined. If $u=v$, both denote the trivial path at $u$.

Let $G$ be as in Theorem~\ref{thm:main}. Suppose that $G$ has no $2n$-cycle and that
\begin{equation}\label{eq:m}
                         m\le(k+1)\delta-k^2 .
\end{equation}
Let $v_0\ldots v_r$ be a longest path in $G$. All neighbours of $v_0$ lie
on this path, so $d(v_0)\ge k$ gives an edge $v_0v_j$ with $j\ge k$.
Thus every longest cycle $C$ has at least $j+1>k$ vertices. Since $G$
has no $2n$-cycle, $X\setminus V(C)\ne\varnothing$. For each $x\in X\setminus V(C)$,
the Fan Lemma~\cite{BM} gives an $(x,C)$-fan with $k$ paths.

A \emph{triple} $(C,x,F)$ consists of a longest cycle $C$ of $G$, a vertex
$x\in X\setminus V(C)$ and an $(x,C)$-fan $F$. Let $T=V(F)\cap V(C)$ be the
set of ends of $F$ on $C$ and let $t=|T|$. Denote by $D$ the component
of $G-V(C)$ containing $x$. For another triple $(C',x',F')$, define
$T'$, $t'$ and $D'$ analogously.

\smallskip
\noindent\textbf{Definition} (adapted from ~\cite{K}).
We say that $(C',x',F')$ is \emph{better} than $(C,x,F)$ if one of the following holds.
\begin{enumerate}
\item\label{best:paths} $t'>t$.
\item\label{best:ends} $t'=t$ and $|T'\cap Y|>|T\cap Y|$.
\item\label{best:edges} $t'=t$, $|T'\cap Y|=|T\cap Y|$ and $|E(F')|<|E(F)|$.
\item\label{best:component} $t'=t$, $|T'\cap Y|=|T\cap Y|$, $|E(F')|=|E(F)|$ and $|V(D')|<|V(D)|$.
\end{enumerate}
A triple is \emph{best} if no triple is better than it. Since $F$ is a tree, $|E(F)|=|V(F)|-1$.

Fix a best triple $(C,x,F)$ and let $2\ell=|V(C)|$. Then $\ell<n\le\delta$.
By~\partref{best:paths}, every triple $(C',x',F')$ satisfies $t'\le t$. In particular, $t\ge k$.

He, Li and Yang~\cite{H} use the successors of $u,v$ as the ends of the path below.
As in Zhang~\cite{Z}, we take the first vertices of $X$ after $u,v$, respectively.

\begin{observation}\label{obs:join}
Let $u,v$ lie on an oriented cycle $H$ and let $a,b$ be the first vertices
of $X$ strictly after $u,v$, respectively. Suppose that $u\forw H a$ and
$v\forw H b$ are vertex-disjoint. If a $(u,v)$-path $R$ meets $H$ only
at $u,v$, then $a\forw H v R u\back H b$ is an $(a,b)$-path containing
$\X H\cup V(R)$.
\end{observation}
\begin{proof}
The path $R$ joins the disjoint subpaths $a\forw H v$ and $u\back H b$
of $H$. This $(a,b)$-path omits from $H$ only the internal vertices of
$u\forw H a$ and $v\forw H b$, all in $Y$.
\end{proof}

Orient $C$ and list $T=\{u_1,\ldots,u_t\}$ in cyclic order, with indices
modulo $t$ in $\{1,\ldots,t\}$. For $u\in V(C)$, let $u^-,u^+$ be its
predecessor and successor on $C$, and $a(u)$ the first vertex of $X$
strictly after $u$. Let $a_i=a(u_i)$, $s_i=a_i^-$, $A=\{a_1,\ldots,a_t\}$
and $\Gamma(v)=N(v)\setminus V(C)$ for $v\in X$. The \emph{attachments}
of $D$ on $C$ form the set $\widetilde T=\{u\in V(C):N(u)\cap V(D)\ne\varnothing\}$.
Every end of $F$ on $C$ lies in $\widetilde T$. We adapt the argument of Kostochka et al.~\cite{K}.

\begin{lemma}\label{lem:fan}
Every edge of $G$ joining $x$ to a vertex of $C\cup F$ belongs to $F$.
For each $z\in\X C\setminus T$, we have
$|\Gamma(z)\cap\Gamma(x)|\le t-d(x,C)$. Moreover, $n\ge t+k$ and
$\ell+d(x,C)\le n+t-k$. If $u\in\widetilde T$, then $a(u)\notin\widetilde T$.
For distinct $u,v\in\widetilde T$,
\begin{equation}\label{eq:common}
 N(a(u))\cap N(a(v))\subseteq\Y C\setminus\{u^+,v^+\}.
\end{equation}
In particular, the sets $\Gamma(z)$, $z\in A\cup\{x\}$, are pairwise disjoint.
\end{lemma}
\begin{proof}
If $u_i\forw C u_{i+1}$ had no internal vertex in $X$, replacing it by
the $(u_i,u_{i+1})$-path in $F$ would give a cycle containing $\X C\cup\{x\}$,
longer than $C$. Counting one such internal vertex for each $i$ and the
vertices of $T\cap X$ gives $\ell\ge t+|T\cap X|$.

If $z\in (N(x)\cap V(C))\setminus T$, adding $xz$ to $F$ gives a fan with $t+1$ paths
and hence a better triple by~\partref{best:paths}. Suppose that $w\in N(x)\cap V(F)$ but $xw\notin E(F)$.
Let $P$ be the path of $F$ through $w$. Replacing $xPw$ by $xw$ gives a fan $F'$
with $T'=T$ and $|E(F')|<|E(F)|$, so $(C,x,F')$ is better by~\partref{best:edges}. Thus every
edge from $x$ to $C\cup F$ belongs to $F$.

Let $z\in\X C\setminus T$. For each $y\in\Gamma(z)\cap\Gamma(x)$ we have
$y\in V(F)$. Otherwise $xyz$ meets $F$ only at $x$, and adding $xyz$ to $F$ gives
a fan with $t+1$ paths and a better triple by~\partref{best:paths}. Thus $xy\in E(F)$. Of the $t$ edges of $F$ at $x$,
exactly $d(x,C)$ end on $C$, so $|\Gamma(z)\cap\Gamma(x)|\le t-d(x,C)$.

Since $d(x,C\cup F)=t\le\ell<\delta$, choose $y\in N(x)\setminus V(C\cup F)$.
Thus $y$ has no neighbour in $\X C\setminus T$, for otherwise $xy\in E(F)$ as just proved. Hence
$k\le d(y)\le n-\ell+|T\cap X|$, so $n\ge k+\ell-|T\cap X|\ge k+t$.
Since $N(x)\cap V(C)\subseteq T\cap Y$, we also have
$\ell+d(x,C)\le n-k+|T\cap X|+|T\cap Y|=n+t-k$.

If two attachments were consecutive on $C$, we could replace the edge
between them by a path of length at least two with all internal vertices
in $D$, since $D$ is connected. This would give a cycle longer than $C$.

We claim that no cycle $C'$ contains $\X C\cup\widetilde T$ and meets
$D$ in exactly one vertex $w\in Y$. Suppose that such a cycle $C'$ exists.
As $\X C\subseteq\X{C'}$, we have $|V(C')|\ge2\ell$, so $C'$ is longest.
Since $V(C')\cap V(D)=\{w\}\subseteq Y$, we have $x\notin V(C')$.
Moreover, $T\subseteq\widetilde T\subseteq V(C')$ and $V(F)\setminus T\subseteq V(D)$,
so $F$ meets $C'$ in $T$ and possibly at $w$.

Suppose first that $w\in V(F)$. Let $P$ be the path of $F$ through $w$ and
let $u$ be its end on $C$. Replacing $P$ by $xPw$ gives an $(x,C')$-fan $F'$
with $T'=(T\setminus\{u\})\cup\{w\}$. Thus $t'=t$. If $u\in X$, then
$|T'\cap Y|=|T\cap Y|+1$ since $w\in Y$. Hence $(C',x,F')$ is better
than $(C,x,F)$ by~\partref{best:ends}. If $u\in Y$, then $|T'\cap Y|=|T\cap Y|$
but $|E(F')|=|E(F)|-|E(wPu)|<|E(F)|$ since $w\notin V(C)$.
In this case $(C',x,F')$ is better by~\partref{best:edges}.

If $w\notin V(F)$, then $F'=F$ is an $(x,C')$-fan with $T'=T$ and $|E(F')|=|E(F)|$.
Every edge leaving $D$ ends in $\widetilde T\subseteq V(C')$. Thus the component $D'$
of $G-V(C')$ containing $x$ satisfies $V(D')\subseteq V(D)\setminus\{w\}$.
Hence $|V(D')|<|V(D)|$ and $(C',x,F')$ is better by~\partref{best:component}.
All three cases contradict the choice of $(C,x,F)$.

Suppose that $u,a(u)\in\widetilde T$. Since no two attachments are
consecutive on $C$, we have $u\in X$ and $u^+\notin\widetilde T$.
Replace $uu^+a(u)$ on $C$ by a $(u,a(u))$-path of length at least two
with all internal vertices in $D$. The resulting cycle contains
$\X C\cup\widetilde T$. As $C$ is longest, the path has length two
and its internal vertex lies in $Y$, contrary to the claim.

For distinct $u,v\in\widetilde T$, the subpaths $u\forw C a(u)$ and $v\forw C a(v)$
are disjoint, since neither contains the initial vertex of the other.
Let $R$ be a $(u,v)$-path of length at least two with all internal vertices
in $D$. By Observation~\ref{obs:join}, the path $P=a(u)\forw C v R u\back C a(v)$
contains $\X C\cup\widetilde T$ and omits precisely $\{u^+,v^+\}\cap Y$ from $C$.
If~\eqref{eq:common} fails, $a(u),a(v)$ have a common neighbour $y$
outside $C$ or in $\{u^+,v^+\}\cap Y$. Since $a(u)\notin\widetilde T$,
we have $y\notin V(D)$ and hence $y\notin V(P)$. Adding $a(u)ya(v)$ to $P$
gives a cycle containing $\X C\cup\widetilde T$. If $R$ has an internal
vertex in $X$, the cycle is longer than $C$. Otherwise the cycle meets $D$
in exactly one vertex of $Y$, contrary to the claim. Finally, $\Gamma(x)\subseteq V(D)$ and
$\Gamma(a_i)\cap V(D)=\varnothing$ for each $i$.
\end{proof}

We call a path $P$ with both ends in $X$ \emph{long} if $|\X P|>\ell$.
For distinct $p,q$, let $F_{pq}$ be the $(u_p,u_q)$-path in $F$.
By Observation~\ref{obs:join} and Lemma~\ref{lem:fan}, the path
\begin{equation}\label{eq:P}
 P_{pq}=a_p\forw C u_q F_{pq}u_p\back C a_q
\end{equation}
is long since it contains $\X C\cup\{x\}$. Moreover, $\Y C\setminus\Y{P_{pq}}\subseteq\{s_p,s_q\}$.
If $u_i\in X$, then $s_i=u_i^+$ and~\eqref{eq:common} gives $N(s_i)\cap A=\{a_i\}$.

\begin{definition}\label{def:labels}
For $y\in\Y C$ and $v\in X$, define their sets of labels in $\{1,\ldots,t\}$ by
\[
 B_y=\{i:ya_i\in E(G)\},\qquad
 I_v=\{i:\Gamma(v)\cap\Gamma(a_i)\ne\varnothing\}.
\]
A vertex is \emph{labelled} if its label set is nonempty.
On $C_i=a_i\forw C s_{i+1}$, the \emph{rank} of a label is its position,
starting at $1$, in the order
\begin{equation}\label{eq:ranks}
                        i,\ i-1,\ \ldots,\ i+1 \pmod t .
\end{equation}
If the least and greatest ranks at a vertex are $l$ and $r$, its
\emph{rank interval} is $[l,r]$, of length $r-l$. For $t=4$ the order
on $C_2$ is $2,1,4,3$, so labels $1,3$ have ranks $2,4$, respectively.
\end{definition}

Since $a_i$ lies strictly between $u_i$ and $u_{i+1}$ on $C$, the sets
$V(C_i)$ partition $V(C)$. By Lemma~\ref{lem:fan} and
$|\Gamma(a_i)|\ge\delta-\ell>0$, we have $I_{a_i}=\{i\}$.
If $p$ precedes $q$ in~\eqref{eq:ranks}, then $i$ occurs in the cyclic
list $p,p+1,\ldots,q-1$. Thus $a_i\forw C u_{i+1}$ lies on $a_p\forw C u_q$.

\begin{lemma}\label{lem:local}
Let $v$ precede $w$ on $C_i$. Suppose that a label $q$ at $v$ has greater
rank than a label $p$ at $w$. Then there is a cycle $Z$ with
$\X Z\subseteq\X{P_{pq}}$ omitting precisely the internal vertices of
$v\forw C w$ from $P_{pq}$. No omitted vertex lies in $T$ and at least one lies in $X$.
\end{lemma}
\begin{proof}
Since the only rank at $a_i$ is $1$, we have $v\ne a_i$ and $v,w\notin A$.
If $u_{i+1}\in Y$, then $s_{i+1}=u_{i+1}$. If $u_{i+1}\in X$, then
$s_{i+1}$ has only label $i+1$, of rank $t$, so $w\ne s_{i+1}$.
Thus $v,w$ lie on $a_i\forw C u_{i+1}$, with no end of $F$ between them.
Since $p$ precedes $q$ in~\eqref{eq:ranks}, the distinct vertices $a_p,v,w,a_q$
occur in this order on $P=P_{pq}$ oriented from $a_p$ to $a_q$.

For $(j,z)\in\{(q,v),(p,w)\}$, let $R_j=za_j$ if $z\in Y$. If $z\in X$,
choose $\beta_j\in\Gamma(z)\cap\Gamma(a_j)$ and let $R_j=z\beta_j a_j$.
By Lemma~\ref{lem:fan}, the internal vertices of $R_p,R_q$, if any,
are distinct and lie outside $C\cup D$. Hence
\[
                  Z=a_p\forw P v R_q a_q\back P w R_p a_p
\]
is a cycle omitting precisely the internal vertices of $v\forw C w$
from $P$. Only vertices of $Y$ are added. As $|\X Z|\le\ell<|\X P|$,
some omitted vertex lies in $X$.
\end{proof}

\begin{definition}\label{def:descent}
List the labelled vertices of $C_i$ in order from $a_i$ to $s_{i+1}$.
Two consecutive vertices $v,w$ in this list form a \emph{descent} if
the greatest rank at $v$ exceeds the least rank at $w$.
\end{definition}

Let $\nu$ count the descents and $g_X,g_Y$ the unlabelled vertices of
$\X C,\Y C$, respectively. Put $B_y^*=B_y\cup I_{y^+}$ for $y\in\Y C$.
Writing $r_+=\max\{r,0\}$, let
\[
 \lambda_Y=\sum_{y\in\Y C}\pos{|B_y|-1},\quad
 \lambda_X=\sum_{v\in\X C}\pos{|I_v|-1},\quad
 \lambda^*=\sum_{y\in\Y C}\pos{|B_y^*|-1}.
\]

\begin{lemma}\label{lem:counts}
Every vertex of $X\setminus V(C)$ has at most one label. Moreover,
\begin{equation}\label{eq:mu}
 \lambda^*\ge\lambda_Y+\lambda_X,\qquad
 \lambda_X\ge tk-n+1+g_X,\qquad
 \lambda_Y+2\lambda_X\le(t-1)\ell .
\end{equation}
\end{lemma}
\begin{proof}
Suppose that $v\in X\setminus V(C)$ has distinct labels $p,q$.
For $i\in\{p,q\}$ choose $\beta_i\in\Gamma(v)\cap\Gamma(a_i)$.
By Lemma~\ref{lem:fan}, $\beta_p,\beta_q$ are distinct and outside $D$.
Since $v\beta_p\in E(G-V(C))$, also $v\notin V(D)$. Hence $a_p\beta_p v\beta_q a_q$
meets $P_{pq}$ only at its ends and completes a cycle containing
$\X C\cup\{x\}$, longer than $C$.

For each $i$, choose $\beta\in\Gamma(a_i)$. Every neighbour of $\beta$
has label $i$, so at least $k$ vertices have label $i$. Since $I_x=\varnothing$ and only vertices on $C$
can have two or more labels,
\[
 tk\le\sum_{v\in X}|I_v|
 =|\{v\in X:I_v\ne\varnothing\}|+\lambda_X\le n-1-g_X+\lambda_X .
\]
For $y\in\Y C$, we have $|B_y\cap I_{y^+}|\le1$. Indeed, if $y^+\in A$,
then $|I_{y^+}|=1$. Otherwise $y,y^+$ lie on the same $C_i$.
If two labels were common to $y,y^+$, the higher rank at $y$ and the lower
at $y^+$ would give a vertex of $X$ strictly between $y$ and $y^+$ on $C$
by Lemma~\ref{lem:local}, contrary to $yy^+\in E(C)$. Thus
$\pos{|B_y^*|-1}\ge\pos{|B_y|-1}+\pos{|I_{y^+}|-1}$.
Summing over $y\in\Y C$ gives $\lambda^*\ge\lambda_Y+\lambda_X$,
as $y\mapsto y^+$ is a bijection from $\Y C$ to $\X C$.

For the descents $(v,w)$, the paths $v\forw C w$ have disjoint interiors,
each containing an unlabelled vertex of $X$ by Lemma~\ref{lem:local}.
Thus $\nu\le g_X$. Splitting the $t$ lists at the descents gives $t+\nu$
nonempty lists.
For the successive rank intervals $[l_j,r_j]$, $1\le j\le h$, in any
one list, we have $r_j\le l_{j+1}$ for $j<h$. Hence
\[
 \sum_{j=1}^h(r_j-l_j)=r_h-l_1-\sum_{j=1}^{h-1}(l_{j+1}-r_j)\le t-1.
\]
A vertex of $C$ with $b\ge1$ labels contributes $b-1$ to $\lambda_Y+\lambda_X$,
at most the length of its rank interval. Thus
\begin{equation}\label{eq:runs}
              \nu\le g_X,\qquad \lambda_Y+\lambda_X\le(t+\nu)(t-1).
\end{equation}
Equality in the second bound requires $l_1=1$, $r_h=t$ and $r_j=l_{j+1}$
for $j<h$ in every list. Each labelled vertex of $C$ must also
have a label of every rank in its interval. Since $I_{a_i}=\{i\}$ for every $i$,
$\lambda_X\le(\ell-t-g_X)(t-1)$. Adding this bound to~\eqref{eq:runs} gives
$\lambda_Y+2\lambda_X\le(\ell+\nu-g_X)(t-1)\le\ell(t-1)$.
\end{proof}

Let $s=t-k$ and let $r_0$ count the vertices of $Y\setminus V(C)$
with no neighbour in $A\cup\{x\}$. By the disjointness in Lemma~\ref{lem:fan},
\begin{equation}\label{eq:outside}
 m-\ell-r_0=\sum_{v\in A\cup\{x\}}|\Gamma(v)|
 =\sum_{v\in A\cup\{x\}}d(v)-d(x,C)-\sum_{a\in A}d(a,C).
\end{equation}
Counting edges between $A$ and $\Y C$ gives
$\sum_{a\in A}d(a,C)=\sum_{y\in\Y C}|B_y|=\ell-g_Y+\lambda_Y$.
Substituting in~\eqref{eq:outside} and collecting the nonnegative terms
in $\rho$, we obtain
\begin{equation}\label{eq:budget}
\begin{aligned}
 \rho&=g_Y+r_0+(t-d(x,C))+\bigl((k+1)\delta-k^2-m\bigr)
              +\sum_{v\in A\cup\{x\}}(d(v)-\delta),\\
 \lambda_Y&=k^2+s\delta-t+\rho=t(t-1)+s(\delta-t-k)+\rho .
\end{aligned}
\end{equation}
Since $s\ge0$ and $\delta\ge n$,~\eqref{eq:mu} and~\eqref{eq:budget} give
$(t-1)\ell\ge k^2+sn-t+\rho+2(tk-n+1+g_X)$.
Adding $(t-1)(n-\ell)$ to both sides and using $t-s=k$, we obtain
\begin{equation}\label{eq:smalln}
 (k+1)n\ge k^2+2tk+1+2g_X+\rho+(t-1)(n-\ell-1).
\end{equation}
Since $n-\ell\ge1$ and $\rho\ge t-d(x,C)$, Lemma~\ref{lem:fan} gives
$\rho+(t-1)(n-\ell-1)\ge t-d(x,C)+n-\ell-1\ge k-1$.
Thus~\eqref{eq:smalln} and $t\ge k$ give $(k+1)n\ge3k^2+k=(k+1)(3k-2)+2$,
so $n\ge3k-1$. Finally, by~\eqref{eq:runs} and~\eqref{eq:budget},
\begin{equation}\label{eq:g}
 (t-1)g_X\ge(t-1)\nu\ge s(\delta-t-k)+\rho+\lambda_X .
\end{equation}

\section{The number of paths in the fan}\label{sec:arms}
To bound $\lambda^*$, we adapt the degree counts in~\cite{K,KLZ} and the
argument for disjoint neighbourhoods in~\cite{Z} to the ends of a long path.

Let $P$ be a long path oriented from $u$ to $v$ and let $h=|\X P|$.
An internal vertex $z\in\X P$ with predecessor $z_P^-$ and successor $z_P^+$
on $P$ is a \emph{crossing vertex} of $P$ if $vz_P^-,uz_P^+\in E(G)$. Let $\gamma=0$ if $t=k$ and
$\gamma=t-3$ if $t>k$.

\begin{lemma}\label{lem:cross}
If $P$ has $b$ crossing vertices, then $d(u,P)+d(v,P)\le h+b\le n+\gamma$.
\end{lemma}
\begin{proof}
For each internal vertex $z\in\X P$, at most one of $vz_P^-,uz_P^+$
is an edge of $G$ unless $z$ is a crossing vertex. Counting also the first
and last edges of $P$, we have $d(u,P)+d(v,P)\le2+(h-2)+b$.
Since $h\le n$, we may assume that $b>0$.

For each crossing vertex $z$, the cycle $u\forw P z_P^-v\back P z_P^+u$
has vertex set $V(P)\setminus\{z\}$. Thus $h-1\le\ell<h$, so $h=\ell+1$
and this cycle is longest in $G$. We claim that the sets
$\Gamma_P(w)=N(w)\setminus V(P)$, where $w$ is an end or a crossing
vertex of $P$, are pairwise disjoint.

Suppose that two of these vertices have a common neighbour $\beta$
outside $P$. For $u,v$ we obtain the cycle $u\forw P v\beta u$. For $u,z$
or $v,z$ with $z$ a crossing vertex, we obtain the cycle
$u\beta z\forw P vz_P^-\back P u$ or $v\beta z\back P uz_P^+\forw P v$,
respectively. For crossing vertices $z,z'$ in this order on $P$, any
$(z,z')$-path $R$ meeting $P$ only at $z,z'$ gives the cycle
\[
                  u\forw P z R z'\forw P v (z')_P^-\back P z_P^+ u .
\]
Here $(z')_P^-=z_P^+$ is allowed. If $\beta$ is adjacent to $z,z'$, take
$R=z\beta z'$. Each cycle contains all $\ell+1$ vertices of $\X P$,
contrary to the choice of $C$.

For each crossing vertex $z$, let $b_z$ be the number of vertices in
$X\setminus V(P)$ with a neighbour in $\Gamma_P(z)$. Suppose that $w$ is counted
by both $b_z$ and $b_{z'}$, where $z$ precedes $z'$ on $P$. Choose neighbours
$\beta\in\Gamma_P(z)$ and $\beta'\in\Gamma_P(z')$ of $w$, distinct by the claim.
Taking $R=z\beta w\beta'z'$ gives a cycle containing $\X P\cup\{w\}$,
again longer than $C$. Hence $\sum_z b_z\le n-h$.

Fix a crossing vertex $z$. The cycle $C'=u\forw P z_P^-v\back P z_P^+u$
is longest and $z\in X\setminus V(C')$. The edges from $z$ to $\Y P$ form a
$(z,C')$-fan, so $d(z,P)\le t$ by~\partref{best:paths}. Thus $|\Gamma_P(z)|\ge\delta-t\ge n-t\ge k$
by Lemma~\ref{lem:fan}. Let $M$ be a maximal matching between $\Gamma_P(z)$ and
$\X P\setminus\{z\}$. If $M$ covers $\Gamma_P(z)$, then $|M|\ge k$.
Otherwise choose an unmatched $\beta\in\Gamma_P(z)$. At most $b_z$ of its
neighbours lie outside $P$. By maximality, $M$ covers every neighbour of
$\beta$ in $\X P\setminus\{z\}$. Hence $|M|\ge d(\beta)-1-b_z\ge k-1-b_z$.

Add $z\beta w$ to the fan for each $\beta w\in M$ with $\beta\in\Gamma_P(z)$.
These paths meet only at $z$ since $M$ is a matching. Their internal
vertices lie outside $P$, and their ends on $C'$ lie in $X$ whereas the
original ends lie in $Y$. If the resulting $(z,C')$-fan $F'$ had more than
$t$ paths, $(C',z,F')$ would be better by~\partref{best:paths}. Thus
$d(z,P)+k-1-b_z\le d(z,P)+|M|\le t$.

If $s=0$, then $b_z\ge d(z,P)-1\ge1$ for each $z$, so $b\le\sum_z b_z\le n-h$.
Suppose that $s\ge1$. Then $|\Gamma_P(z)|\ge\delta-s-1-b_z$. Since
$|\Gamma_P(u)|+|\Gamma_P(v)|\ge 2\delta-h-b$, counting $\Y P$ and the
pairwise disjoint neighbourhoods outside $P$ gives
\[
 m\ge (h-1)+(2\delta-h-b)+b(\delta-s-1)-(n-h).
\]
Suppose that $h+b\ge n+t-2$. Since $\delta-s-2\ge2k-2>0$, substituting
$b\ge n-h+t-2$ and $s=t-k$ gives
\[
 m-(k+1)\delta+k^2\ge(k-1)(t-3)+(s-1)(\delta-t-k)+(n-h)(\delta-s-3).
\]
Since $t>k\ge3$ and $\delta\ge n\ge t+k$, the right-hand side is positive, contrary to~\eqref{eq:m}.
\end{proof}

For $y\in\Y C$, let $\omega_y=\pos{|B_y^*|-1}$ and
$Y^*=\{y\in\Y C:\omega_y>0\}$. Then $\lambda^*=\sum_{y\in Y^*}\omega_y$.
Draw $C$ on a circle and place a point $\xi_i$ strictly between $s_i$ and $a_i$
for each $i$. We take cyclic orders in the direction of $C$.
Let $J$ be the bipartite graph with parts $Y^*$ and $\{\xi_1,\ldots,\xi_t\}$
in which $y\xi_i$ is an edge if and only if $i\in B_y^*$. Draw the edges
as chords. Two chords \emph{cross} if their interiors meet.

For each chord $y\xi_i$, define a path $R_i(y)$ in $G$ as follows.
If $i\in B_y$, let $R_i(y)=a_i y$. Otherwise $i\in I_{y^+}$ and $y^+\ne a_i$.
Choose $\beta_i(y)\in\Gamma(a_i)\cap\Gamma(y^+)$ and let
$R_i(y)=a_i\beta_i(y)y^+$. For each $y\in Y^*$, let
$K_y=\{\beta_i(y):i\in B_y^*\setminus B_y\}$.
If $s_i\in Y^*$, then $K_{s_i}=\varnothing$ since $I_{a_i}=\{i\}\subseteq B_{s_i}$.

We claim that $y^-\notin\widetilde T$ for every $y\in Y^*$. Suppose that
$y^-\in\widetilde T$ for some $y\in Y^*$. For every $u_j\ne y^-$,~\eqref{eq:common} gives
$N(y^+)\cap N(a_j)\subseteq\Y C\setminus\{y\}$ since $a(y^-)=y^+$.
Thus $j\notin B_y\cup I_{y^+}$ whenever $u_j\ne y^-$, contrary to $|B_y^*|\ge2$.

We use a P\'osa rotation~\cite{P} when $R_i(y)=a_i y$. When $R_i(y)=a_i\beta_i(y)y^+$,
we omit $y$ and join $a_i$ to $y^+$ through $\beta_i(y)$.

\begin{observation}\label{obs:chords}
Let $P=P_{pq}$, $p\ne q$. Suppose that $\xi_p e\in E(J)$ and $\xi_p,e,\xi_q$
occur in this cyclic order. Then $G$ has an $(e^-,a_q)$-path containing
$\X P$. If also $\xi_q c\in E(J)$ and $\xi_p,c,e,\xi_q$ occur in this
cyclic order, then $G$ has a $(c^-,e^-)$-path containing $\X P$.
\end{observation}
\begin{proof}
Orient $P$ from $a_p$ to $a_q$ and write $\le_P$ for this order.
Let $e'$ be the end of $R_p(e)$ other than $a_p$.
We first show that $e^-,e,e'$ lie on $a_p\forw C u_q$. If $e\ne s_q$,
then $e^-,e,e^+$ lie on this subpath. If $e=s_q$, then $u_q=s_q$,
since $u_q\in X$ would imply $B_{s_q}^*=\{q\}$, and $e'=e$ since
$K_{s_q}=\varnothing$. Delete $e^-e$ from $P$, and delete $e$ as well
if $e'=e^+$. Joining $a_p$ to $e'$ by $R_p(e)$ gives the path
\begin{equation}\label{eq:first}
                  e^-\back P a_p R_p(e)e'\forw P a_q .
\end{equation}
If $e^-=a_p$, then $R_p(e)=a_pe$ and~\eqref{eq:first} is $P$ itself.

Let $c'$ be the end of $R_q(c)$ other than $a_q$. Since $c,e\in Y$ and
$c$ precedes $e$ on $a_p\forw C u_q$, their order on $P$ satisfies
$a_p\le_P c^-<_P c\le_P c'\le_P e^-<_P e\le_P e'<_P a_q$.
Delete $c^-c$ from~\eqref{eq:first} and also $c$ if $c'=c^+$. Joining
$a_q$ to $c'$ by $R_q(c)$ gives the path
\begin{equation}\label{eq:second}
          c^-\back P a_p R_p(e)e'\forw P a_q R_q(c)c'\forw P e^- .
\end{equation}
In~\eqref{eq:second}, the first subpath is trivial if $c^-=a_p$ and the last if $c'=e^-$.
By Lemma~\ref{lem:fan}, the internal vertices of $R_p(e),R_q(c)$, if any,
are distinct and lie outside $C\cup D$. Only $e$ may be omitted in~\eqref{eq:first}
and only $c,e$ in~\eqref{eq:second}. As $c,e\in Y$, both paths contain $\X P$.
\end{proof}

\begin{figure}[htbp]
\centering
\begin{tikzpicture}[thick,>=stealth,font=\small]
\definecolor{conn}{RGB}{13,92,113}
\begin{scope}[shift={(1.3,.05)}]
\draw[thin,gray] (0,0) circle(1.08);
\foreach \pt/\angle/\lab in {p/145/\xi_p,c/35/c,e/-35/e,q/215/\xi_q}{
 \coordinate (\pt) at (\angle:1.08);
 \fill (\pt) circle(1.5pt);
 \node at (\angle:1.4) {$\lab$};}
\draw[conn] (p)--(e) (q)--(c);
\end{scope}
\begin{scope}[shift={(3.65,.05)}]
\foreach \xx/\lab in {0/a_p,1.45/c^-,2/c,4.05/e^-,4.6/e,6.95/a_q}{
 \fill (\xx,0) circle(1.6pt);
 \node[below=2pt] at (\xx,0) {$\lab$};}
\draw[->] (1.45,0)--(0,0);
\draw[->] (2,0)--(4.05,0);
\draw[->] (4.6,0)--(6.95,0);
\draw[gray,dashed] (1.45,0)--(2,0) (4.05,0)--(4.6,0);
\draw[conn,->] (0,0) to[out=55,in=125] node[above] {$R_p(e)$} (4.6,0);
\draw[conn,->] (6.95,0) to[out=230,in=310] node[below] {$R_q(c)$} (2,0);
\end{scope}
\end{tikzpicture}
\caption{Two crossing chords of $J$ and the resulting $(c^-,e^-)$-path
when $c'=c$ and $e'=e$. The dashed edges $c^-c$ and $e^-e$ are deleted from $P_{pq}$.}
\label{fig:cross}
\end{figure}
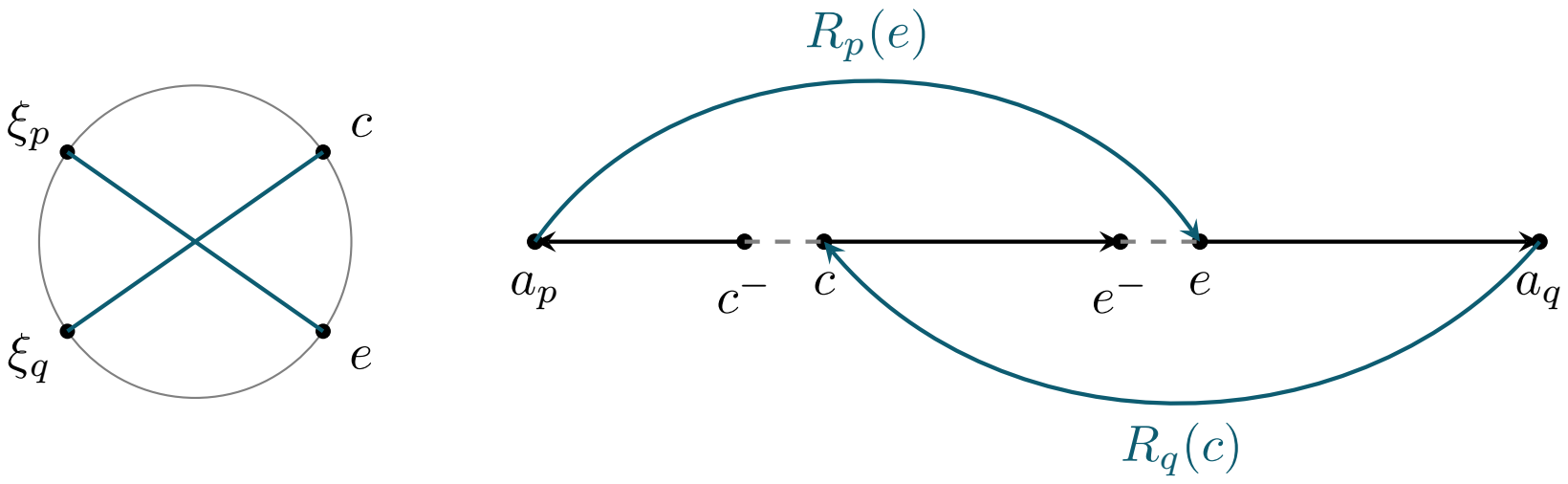

Since the ends of two crossing chords alternate, we may name the chords
$\xi_p e,\xi_q c$ so that $\xi_p,c,e,\xi_q$ occur in this cyclic order
(Figure~\ref{fig:cross}). By~\eqref{eq:P}, the path in~\eqref{eq:second} omits
at most $c,e,s_p,s_q$ from $\Y C$. An omitted vertex adjacent to both ends
would close the path to a cycle containing more than $\ell$ vertices of $X$.
Thus each omitted vertex contributes at most one to the degree sum on $C$.
Applying Lemma~\ref{lem:cross} to the long path in~\eqref{eq:second} gives
\begin{equation}\label{eq:pair}
                    d(c^-,C)+d(e^-,C)\le n+\gamma+4 .
\end{equation}

\begin{lemma}\label{lem:weight}
Let $\tau=\sum_{y\in Y^*}\omega_y d(y^-,C)$. Then
\begin{align}
 \delta\lambda^*-\tau
  &\le (t-1)\bigl(k(\delta-k)-\ell+d(x,C)+g_Y+r_0\bigr),\label{eq:off}\\
 \tau&\le \tfrac12(n+\gamma+4)\bigl(\lambda^*-2(t-1)\bigr)
                         +2(t-1)\ell .\label{eq:on}
\end{align}
\end{lemma}
\begin{proof}
For $S\subseteq Y^*$, let $J_S=J[S\cup\{\xi_1,\ldots,\xi_t\}]$ and
$\omega(S)=\sum_{y\in S}\omega_y$. If no two chords of $J_S$ cross, then
\begin{equation}\label{eq:plane}
 \omega(S)=|E(J_S)|-|S|\le2(t-1).
\end{equation}
If $J_S$ has $c$ components, Euler's formula gives
$|E(J_S)|-|S|-t+c\ge\omega(S)-t+1$ bounded faces.
Each bounded face has at least two corners in $S$, counted with multiplicity,
since its boundary contains a cycle and $J_S$ is bipartite. Each $y\in S$ lies on the outer face, so
at most $|B_y^*|-1$ corners at $y$ belong to bounded faces. Thus
$2(\omega(S)-t+1)\le\omega(S)$. If $J_S$ is a forest, then
$|E(J_S)|\le t+|S|-1$, so $\omega(S)\le t-1$.

To prove~\eqref{eq:off}, give each pair $(y,\beta)$ with $y\in Y^*$ and
$\beta\in\Gamma(y^-)$ weight $\omega_y$. For $\beta\in Y\setminus V(C)$,
let $S_\beta=\{y\in Y^*:\beta\in\Gamma(y^-)\setminus K_y\}$.
Since $y^-\notin\widetilde T$ for $y\in Y^*$, we have $S_\beta=\varnothing$
for $\beta\in\Y D$, in particular for $\beta\in\Gamma(x)$.
Suppose that $\xi_p e$ and $\xi_q c$ cross in $J_{S_\beta}$, with
$\xi_p,c,e,\xi_q$ in this cyclic order. Since $\beta\notin V(C\cup D)\cup K_c\cup K_e$,
the path in~\eqref{eq:second} avoids $\beta$. Adding $c^-\beta e^-$ gives
a cycle containing $\X{P_{pq}}$, longer than $C$. Thus no two chords of
$J_{S_\beta}$ cross and $\omega(S_\beta)\le2(t-1)$ by~\eqref{eq:plane}.

Suppose that $\beta\in\Gamma(a_j)$. Let $<$ denote the order around the circle ending at $\xi_j$.
If $\xi_p y\in E(J_{S_\beta})$ and $\xi_p<y$, then $\xi_p<y<\xi_j$.
With $e=y$ and $q=j$, the $(y^-,a_j)$-path in~\eqref{eq:first} avoids
$\beta$ since $\beta\notin V(C\cup D)\cup K_y$. Adding $y^-\beta a_j$ gives
a cycle containing $\X{P_{pj}}$, longer than $C$. Thus each $y\in S_\beta$ precedes all its neighbours.

If $J_{S_\beta}$ contains a cycle $H$, take the last $y\in S_\beta\cap V(H)$.
Let $\xi_p<\xi_q$ be its neighbours on $H$ and $y'$ the other neighbour
of $\xi_p$ on $H$. Then $y'<y<\xi_p<\xi_q$, so $y'\xi_p$ and $y\xi_q$
cross, contradicting the noncrossing property of $J_{S_\beta}$. Hence $J_{S_\beta}$ is a forest and $\omega(S_\beta)\le t-1$.

It remains to count the pairs $(y,\beta)$ with $\beta\in\Gamma(y^-)\cap K_y$.
Then $\beta=\beta_p(y)$ for some $p\in I_{y^+}\setminus B_y$, and $p\in I_{y^-}$
since $\beta\in\Gamma(y^-)\cap\Gamma(a_p)$. As $K_y\ne\varnothing$, we have
$y\ne s_i$ for every $i$. Thus $y^-,y,y^+$ lie on the same $C_i$.
By Lemma~\ref{lem:local}, the greatest rank at $y^-$ is at most the least
rank at $y^+$, since only $y\in Y$ lies between them. Both equal the
rank of $p$, so $p$ is the only common label. Any $q\in B_y$ would have
this same rank by Lemma~\ref{lem:local} applied to $y^-,y$ and $y,y^+$.
Thus $q=p$, contrary to $p\notin B_y$. Hence $B_y=\varnothing$, and each
of the $g_Y$ unlabelled vertices of $\Y C$ gives at most one pair since
$\beta_p(y)$ is fixed.

Since $d(y^-)\ge\delta$, summing over all pairs gives
\[
 \delta\lambda^*-\tau\le\sum_{y\in Y^*}\omega_y|\Gamma(y^-)|
 =\sum_{\beta\in Y\setminus V(C)}\omega(S_\beta)
 +\sum_{y\in Y^*}\omega_y|\Gamma(y^-)\cap K_y|.
\]
The last sum is at most $(t-1)g_Y$ since $\omega_y\le t-1$.
By the bounds on $\omega(S_\beta)$, the sum over $\beta$ is at most $(t-1)(\sum_i|\Gamma(a_i)|+2r_0)$. Now~\eqref{eq:off} follows from~\eqref{eq:outside} and~\eqref{eq:m}, since
$\sum_i|\Gamma(a_i)|=m-\ell-|\Gamma(x)|-r_0\le k(\delta-k)-\ell+d(x,C)-r_0$.

To prove~\eqref{eq:on}, put $\alpha=\min\{\ell,(n+\gamma+4)/2\}$ and let
$S=\{y\in Y^*:d(y^-,C)>\alpha\}$. Since $d(y^-,C)\le\ell$, every $y\in S$
satisfies $2d(y^-,C)>n+\gamma+4$. By~\eqref{eq:pair}, no two chords of $J_S$
cross. Hence $\omega(S)\le2(t-1)$ by~\eqref{eq:plane}. As $\alpha\le\ell$,
\[
 \tau\le\ell\omega(S)+\alpha\bigl(\lambda^*-\omega(S)\bigr)
 \le2(t-1)\ell+\alpha\bigl(\lambda^*-2(t-1)\bigr).
\]
By~\eqref{eq:mu}, \eqref{eq:budget} and $\delta\ge t+k$,
$\lambda^*\ge t(t-1)\ge2(t-1)$. Now~\eqref{eq:on} follows since $2\alpha\le n+\gamma+4$.
\end{proof}

Adding~\eqref{eq:off} and~\eqref{eq:on} gives
\[
 (2\delta-n-4-\gamma)\lambda^*
 \le2(t-1)\bigl(k(\delta-k)+g_Y+r_0+\ell+d(x,C)-n-4-\gamma\bigr).
\]
By Lemma~\ref{lem:fan}, $\ell+d(x,C)\le n+s$. Since $\delta\ge n$ and
$g_Y+r_0\le\rho$, it follows that
\begin{equation}\label{eq:master}
 (\delta-4-\gamma)\lambda^*
 \le 2(t-1)\bigl(k(\delta-k)+\rho+s-4-\gamma\bigr).
\end{equation}

\begin{lemma}\label{lem:t}
The fan $F$ has exactly $k$ paths.
\end{lemma}
\begin{proof}
Suppose to the contrary that $s=t-k\ge1$. Then $\gamma=t-3$.
Let $r=\delta-k-2t+1$. Using $n\le\delta$ on the left of~\eqref{eq:smalln}
and $\lambda_X\ge tk-\delta+1+g_X$ in~\eqref{eq:g}, we obtain
\begin{align}
 (k+1)r&\ge2(g_X-t+1)+\rho+(t-1)(n-\ell-1),\label{eq:excess}\\
 (t-2)(g_X-t+1)&\ge(s-1)r+\rho .\label{eq:gs}
\end{align}
For~\eqref{eq:gs} we used $s(\delta-t-k)+tk-\delta+1-(t-2)(t-1)=(s-1)r$.
Multiplying~\eqref{eq:excess} by $t-2$ and using~\eqref{eq:gs} and
$(k+1)(t-2)-2(s-1)=(k-1)t$ gives
\[
 (k-1)tr\ge t\rho+(t-1)(t-2)(n-\ell-1)>0 ,
\]
since $\rho+(t-1)(n-\ell-1)\ge k-1$ by the argument following~\eqref{eq:smalln}.
Thus $r\ge1$ and $\rho\le(k-1)r$. By~\eqref{eq:gs},
\begin{equation}\label{eq:Wupper}
 \delta\ge k+2t,\qquad g_X\ge t-1,\qquad \rho\le(k-1)r .
\end{equation}
By~\eqref{eq:mu}, \eqref{eq:budget} and~\eqref{eq:Wupper},
\[
 \lambda^*\ge k^2+s\delta-t+\rho+tk-\delta+t
 =(2t-1)(t-1)+\rho+(s-1)r .
\]
Since $\delta-t-1\ge k+t-1$ and $(\delta-t-1)r\ge(k-1)r\ge\rho$,
\[
 (\delta-t-1)\bigl(\rho+(s-1)r\bigr)
 \ge(k+t-1)\rho+(s-1)\rho=2(t-1)\rho .
\]
Substituting these bounds in~\eqref{eq:master} and using $s-4-\gamma=-k-1$,
we cancel $2(t-1)\rho$ and divide by $t-1$ to obtain
\begin{equation}\label{eq:arms}
 (2t-1)(\delta-t-1)\le2\bigl(k(\delta-k)-k-1\bigr).
\end{equation}
The left-hand side of~\eqref{eq:arms} exceeds the right-hand side by
$(2s-1)(\delta-k-2t)+2(s-1)(t-1)+s+1$, which is positive
by~\eqref{eq:Wupper} and $s\ge1$. This contradiction proves that $t=k$.
\end{proof}

\section{Proof of the main theorem}\label{sec:proof}
By Lemma~\ref{lem:t}, $t=k$, so $s=\gamma=0$. It follows from~\eqref{eq:mu}
and~\eqref{eq:budget} that $\lambda^*\ge k(k-1)+\rho+\lambda_X$. Substituting
this lower bound in~\eqref{eq:master} and using $\delta\ge3k-1>4$, we obtain
\begin{equation}\label{eq:maink}
 (\delta-4)(\rho+\lambda_X-k(k-1))
       \le2(k-1)\bigl(\rho-(k-2)^2\bigr).
\end{equation}
Also, by~\eqref{eq:g} and~\eqref{eq:mu},
\begin{equation}\label{eq:nu}
             (k-1)\nu\ge\rho+\lambda_X\ge\rho+k^2-\delta+1+g_X .
\end{equation}
We need a degree bound for a vertex of the subpath omitted in Lemma~\ref{lem:local}.

\begin{lemma}\label{lem:insert}
Let $Z$ be a cycle in $G$ and let $P$ be a path in $G-V(Z)$ with both
ends in $X$. Suppose that $|\X Z|+|\X P|>\ell$. Then $d(z,Z)\le2k+1$
for some $z\in\X P$. Moreover, if $V(P)=\{z\}$, then $d(z,Z)\le k$.
\end{lemma}
\begin{proof}
Choose a shortest subpath $P'$ of $P$ with both ends in $X$ for which
there is a cycle $Z'$ disjoint from $P'$ such that $V(Z)\subseteq V(Z')$
and $\X{Z'}\cup\X{P'}=\X Z\cup\X P$. Such a pair exists since $P,Z$
satisfy both conditions. If $V(P')=\{z\}$, then
$|\X{Z'}|=|\X Z|+|\X P|-1\ge\ell$. Thus $Z'$ is a longest cycle and
$z\in X\setminus V(Z')$. If $d(z,Z')>t$, the edges from $z$ to $Z'$
form a $(z,Z')$-fan $F'$ for which $(Z',z,F')$ is better by~\partref{best:paths}.
Hence $d(z,Z)\le d(z,Z')\le t=k$.

We may therefore assume that $P'$ has distinct ends $a$ and $b$.
Let $Y'=\Y{Z'}\cup\Y{P'}$ and fix an orientation of $Z'$. For $i\in\{a,b\}$,
let $U_i$ consist of the successors on $Z'$ of the neighbours of $i$ on $Z'$.
Then $U_i\subseteq X$ and $|U_i|=d(i,Z')$. We claim that the sets
$N(v)\setminus Y'$, $v\in U_a\cup U_b$, are pairwise disjoint.

Let $v,w$ be distinct vertices of $U_a\cup U_b$ and let $y,y'$ be
their respective predecessors on $Z'$. Since $yv$ and $y'w$ are disjoint
edges of $Z'$, Observation~\ref{obs:join} gives a $(v,w)$-path with vertex
set $V(Z')\cup V(R)$ for any $(y,y')$-path $R$ meeting $Z'$ only at its ends.

Suppose first that $v,w\in U_i$ for some $i\in\{a,b\}$. Take $R=yiy'$.
If $v,w$ have a common neighbour $\beta$ outside $Y'$, then adding
$v\beta w$ to the resulting path gives a cycle $Z''$ on $V(Z')\cup\{i,\beta\}$.
Deleting $i$ and its neighbour on $P'$ leaves a subpath $P''$ of length $|E(P')|-2$
with both ends in $X$, possibly a trivial path. Since $\beta\notin Y'$, $P''$
is disjoint from $Z''$. Also $V(Z)\subseteq V(Z'')$ and
$\X{Z''}\cup\X{P''}=\X{Z'}\cup\X{P'}$, contrary to the choice of $P'$.

For distinct $v\in U_a$ and $w\in U_b$, take $R=yaP'by'$ even if the sets
overlap. The resulting $(v,w)$-path contains $\X Z\cup\X P$ and meets $Y$
precisely in $Y'$. A common neighbour outside $Y'$ would close this long
path to a cycle longer than $C$, proving the claim. Lemma~\ref{lem:cross}
applied to the same path with $\gamma=0$ gives
\begin{equation}\label{eq:twosets}
                    |N(v)\cap Y'|+|N(w)\cap Y'|\le n .
\end{equation}

Suppose that $|U_a|,|U_b|\ge2k+2$. Choose $k+1$ vertices of $U_a$ and pair
them with distinct unchosen vertices of $U_b$, of which at least $|U_b|-(k+1)\ge k+1$
are available. By~\eqref{eq:twosets}, $|N(v)\setminus Y'|+|N(w)\setminus Y'|\ge2\delta-n$
for each pair $(v,w)$. Since the $2(k+1)$ sets are pairwise disjoint,
summing over the pairs and using $\delta\ge n$ and~\eqref{eq:m} gives
$(k+1)\delta\le(k+1)(2\delta-n)\le m-|Y'|<(k+1)\delta$.
Thus $\min\{d(a,Z),d(b,Z)\}\le\min\{|U_a|,|U_b|\}\le2k+1$.
\end{proof}

\needspace{5\baselineskip}
\begin{lemma}\label{lem:descent}
There is no descent on any $C_i$.
\end{lemma}
\begin{proof}
Suppose to the contrary that there is a descent. Among all descents
choose $(v,w)$ so that $v\forw C w$ has as few internal vertices in $X$
as possible. Let $d$ and $e$ be the numbers of its internal vertices in
$X$ and $Y$, respectively. All $d+e$ vertices are unlabelled. On the
segment $C_i$ containing $v,w$, let $q$ be a label at $v$ of greater rank
than some label $p$ at $w$. By Lemma~\ref{lem:local}, $d\ge1$. Let $P$ be
the subpath of $C_i$ from the first to the last of these $d$ vertices of $X$.
The cycle $Z$ given by Lemma~\ref{lem:local} is disjoint from $P$ and
$\X Z=\X{P_{pq}}\setminus\X P$. Thus $|\X Z|+|\X P|=|\X{P_{pq}}|>\ell$.
Since $\Y C\setminus\Y{P_{pq}}\subseteq\{s_p,s_q\}$ and $Z$ omits exactly
$e$ vertices of $\Y{P_{pq}}$, we have $|\Y C\setminus\Y Z|\le e+2$.

Each $z\in\X P$ lies in $\X C\setminus T$ by Lemma~\ref{lem:local}. The bound in Lemma~\ref{lem:fan} obtained from~\partref{best:paths} and~\partref{best:edges} gives $|\Gamma(z)\cap\Gamma(x)|\le t-d(x,C)=k-d(x,C)$.
As $I_z=\varnothing$, no vertex of $\Gamma(z)\setminus\Gamma(x)$ has a
neighbour in $A\cup\{x\}$. Thus $|\Gamma(z)|\le k-d(x,C)+r_0$.
Since $\rho\ge g_Y+r_0+k-d(x,C)$ by~\eqref{eq:budget} and $Z$ omits at most
$e+2$ vertices of $\Y C$, we obtain
\begin{equation}\label{eq:gap}
 d(z,Z)\ge\delta-|\Gamma(z)|-e-2\ge\delta-\rho-2+(g_Y-e).
\end{equation}

We claim that $\rho\ge\delta-k-2$.

\noindent\textbf{Case 1.} $d=1$. Now $P$ consists of one vertex $z$.
By Lemma~\ref{lem:insert},~\eqref{eq:gap} and $g_Y\ge e$, $k\ge d(z,Z)\ge\delta-\rho-2$.

\noindent\textbf{Case 2.} $d\ge2$. By the choice of $(v,w)$, for every
descent $(v',w')$ the path $v'\forw C w'$ has at least two internal vertices
in $X$ and hence at least one in $Y$. These paths have pairwise disjoint
interiors, all of whose vertices are unlabelled. Thus $g_X\ge2\nu$ and
$g_Y\ge e+\nu-1$. By Lemma~\ref{lem:insert} and~\eqref{eq:gap}, some
$z\in\X P$ satisfies $2k+1\ge d(z,Z)\ge\delta-\rho+\nu-3$.
Substituting $\rho\ge\delta-2k+\nu-4$ and $g_X\ge2\nu$ in~\eqref{eq:nu}
gives $(k-4)\nu\ge k^2-2k-3=(k-4)(k+2)+5$. For $k=3$ this gives
$-\nu\ge0$, contrary to $\nu\ge1$, and for $k=4$ it gives $0\ge5$.
Thus $k\ge5$, so $\nu\ge k+3$ and $\rho\ge\delta-k-1$.

In either case, substituting $\rho\ge\delta-k-2$ and $g_X\ge\nu$
in~\eqref{eq:nu} gives $(k-2)\nu\ge k^2-k-1=(k-2)(k+1)+1$. Hence
$g_X\ge\nu\ge k+2$ and, by~\eqref{eq:mu}, $\lambda_X\ge k^2+k+3-\delta$.
Moving all terms in~\eqref{eq:maink} to the left, we see that the coefficient
of $\rho$ is $\delta-2k-2\ge0$ since $\delta\ge3k-1$. Thus we may replace
$\rho$ by its lower bound $\delta-k-2$ in~\eqref{eq:maink} to obtain
\[
 (\delta-4)(\delta-k^2-2+\lambda_X)\le2(k-1)(\delta-k^2+3k-6).
\]
We write $\delta-4=(\delta-k-1)+(k-3)$ and use $\lambda_X\ge k^2+k+3-\delta$
in the term with coefficient $\delta-k-1$ and $\lambda_X\ge0$ in the term
with coefficient $k-3$. Since both coefficients are nonnegative, we obtain
\begin{align*}
 0&\ge(\delta-k-1)(k+1)+(k-3)(\delta-k^2-2)-2(k-1)(\delta-k^2+3k-6)\\
  &=(k-2)^3+2k+1>0.\qedhere
\end{align*}
\end{proof}

By Lemma~\ref{lem:descent} and~\eqref{eq:nu}, $0=(k-1)\nu\ge\rho+\lambda_X\ge0$.
Thus $\lambda_X=0$ and every summand of $\rho$ in~\eqref{eq:budget} vanishes. Hence
\begin{equation}\label{eq:tight}
 m=(k+1)\delta-k^2,\quad g_Y=r_0=0,\quad d(x,C)=k,\quad
 d(v)=\delta\quad(v\in A\cup\{x\}).
\end{equation}
As shown in Lemma~\ref{lem:fan} using~\partref{best:paths} and~\partref{best:edges}, all $d(x,C)=k$ edges from $x$ to $C$ belong to $F$.
As $t=k$, each path of $F$ has length one and $T=N(x)\cap V(C)\subseteq Y$.
Let $X_0=\X D$. For $1\le i\le k$, let $X_i=\X{C_i}$ and let $b_i=u_{i+1}^-$
be the last vertex of $X_i$ on $C_i$. We take positive indices modulo
$k$ in $\{1,\ldots,k\}$.

By Lemma~\ref{lem:fan} and $r_0=0$, the sets $\Gamma(x),\Gamma(a_1),\ldots,\Gamma(a_k)$
partition $Y\setminus V(C)$. Since no $a_i$ has a neighbour in $D$, we have
$\Y D=\Gamma(x)$. Suppose that $u\in\widetilde T\setminus T$. As $u$ has a
neighbour in $D$ and $D$ is connected, there is an $(x,u)$-path with all
internal vertices in $D$. This path meets $F$ only at $x$ since
$V(F)=T\cup\{x\}$. Adding it to $F$ gives $k+1$ paths and hence
a better triple by~\partref{best:paths}. Hence $\widetilde T=T$. For every $v\in X_0$,
$N(v)\subseteq T\cup\Gamma(x)=N(x)$, with equality since $d(v)\ge\delta=d(x)$.

As $\delta>k$, we may choose $\beta\in\Gamma(x)$. Since $\widetilde T\subseteq Y$,
$\beta$ has no neighbour on $C$. Thus $N(\beta)\subseteq X_0$ and
$|X_0|\ge d(\beta)\ge k$. If $|X_i|=1$ for some $i\ge1$, choose
$v\in X_0\setminus\{x\}$. Since $N(v)=N(x)$, replacing $u_i a_i u_{i+1}$
on $C$ by $u_i x\beta v u_{i+1}$ gives a cycle of length $2\ell+2$,
contrary to the choice of $C$. Hence $|X_i|\ge2$ for $1\le i\le k$.

Let $v\in\X C$. Since $\delta>\ell$, we have $\Gamma(v)\ne\varnothing$.
Also $\Gamma(v)\cap\Gamma(x)=\varnothing$ since $v\notin\widetilde T$.
Thus the partition of $Y\setminus V(C)$ and $\lambda_X=0$ imply that $v$
has a unique label $j$ and $\Gamma(v)\subseteq\Gamma(a_j)$. Since $g_Y=0$,
every vertex of $C$ is labelled. By~\eqref{eq:budget}, $\lambda_Y=k(k-1)$.
Hence equality holds in the second inequality in~\eqref{eq:runs}. On each
$C_i$ the rank intervals cover $[1,k]$, the greatest rank at each vertex
other than the last equals the least rank at its successor, and every
rank in each interval occurs at the corresponding vertex.

Reversing the orientation of $C$ leaves all four quantities in the definition of a best triple unchanged. The ends now occur in the order
$u_1,u_k,\ldots,u_2$, with $b_h$ immediately after $u_{h+1}$. We give \emph{reverse label}
$h$ to the neighbours of $b_h$ on $C$ and to vertices of $X$ sharing a neighbour
outside $C$ with $b_h$. Since the indices of $b_1,\ldots,b_k$ decrease cyclically along the
reversed cycle,~\eqref{eq:ranks} gives the rank order $h,h+1,\ldots,h-1$ on $b_h\back C u_h$.
Applying Lemma~\ref{lem:descent} and~\eqref{eq:nu} in the reverse orientation
gives $\nu=\rho=\lambda_X=0$ for this labelling. Thus $g_Y=r_0=0$ and
$\lambda_Y=k(k-1)$ by~\eqref{eq:budget}, so equality again holds in the second
inequality in~\eqref{eq:runs}.

By Lemma~\ref{lem:fan} and $r_0=0$, the sets $\Gamma(b_i)$ partition
$Y\setminus(V(C)\cup\Gamma(x))$, as do the sets $\Gamma(a_j)$. Since
$\lambda_X=0$ for the reverse labelling, each $v\in\X C$ has a unique
reverse label. By the original labelling each $\Gamma(b_i)$ lies in some
$\Gamma(a_j)$. Both partitions have $k$ nonempty parts, so each $\Gamma(a_j)$
equals exactly one $\Gamma(b_i)$. Thus for some permutation $\pi$ of $\{1,\ldots,k\}$,
\begin{equation}\label{eq:perm}
                    \Gamma(b_i)=\Gamma(a_{\pi(i)}) .
\end{equation}

For distinct $i,j\in\{1,\ldots,k\}$, deleting $u_j a_j$ and $b_{i-1}u_i$
from $C$ leaves the paths $Q=u_i\forw C u_j$ and $L=a_j\forw C b_{i-1}$.
Suppose that a $(u_i,z)$-path and a $(z',u_j)$-path in $G[V(Q)]$ are
vertex-disjoint and together cover $\X Q$. Either path may be trivial. Then no $(z,z')$-path $R$ in $G$ satisfies
\begin{equation}\label{eq:join}
 \X L\subseteq V(R),\qquad V(R)\cap(V(Q)\cup\{x\})=\{z,z'\}.
\end{equation}
Indeed, $R$ would join the two paths to form a $(u_i,u_j)$-path in $G-x$
containing $\X Q\cup\X L=\X C$. Since $u_i,u_j\in N(x)$, adding $u_jxu_i$
would give a cycle containing $\X C\cup\{x\}$, contrary to the choice of $C$.

\begin{figure}[!htb]
\centering
\begin{tikzpicture}[x=1cm,y=1cm,>=stealth,thick,font=\small]
\definecolor{conn}{RGB}{13,92,113}
\foreach \p/\h/\val in {U/0/u_i,A/1.05/a_i,B/2.65/b_i,D/6.6/u_{i+1},E/7.8/a_{i+1},F/9.7/b_{j-1},G/10.9/u_j}{
 \coordinate (\p) at (\h,0);
 \fill (\p) circle(1.5pt);
 \node[below=1pt] at (\p) {$\val$};}
\foreach \p/\h/\val in {R/3.4/\beta,S/4.4/a_j,T/5.84/b_{i-1}}{
 \coordinate (\p) at (\h,.74);
 \fill[conn] (\p) circle(1.5pt);
 \node[above] at (\p) {$\val$};}
\draw (U)--(A) (D)--(E) (F)--(G);
\draw[->] (A)--(B);
\draw[->] (E)--(F);
\draw[dashed,gray] (B)--(D);
\draw[conn] (B)--(R)--(S) (T)--(D);
\draw[->,conn] (S)--(T);
\draw[conn,rounded corners=5pt] (G)--(11.57,-.28)--(11.57,-.93)--(-.67,-.93)--(-.67,-.28)--(U);
\fill[conn] (5.45,-.93) circle(1.6pt) node[above] {$x$};
\end{tikzpicture}
\caption{The path $b_i\beta a_j\forw C b_{i-1}u_{i+1}$ replaces the dashed edge $b_i u_{i+1}$ of $Q$.
Each arrow represents a subpath of $C$ in the chosen orientation.}
\label{fig:perm}
\end{figure}
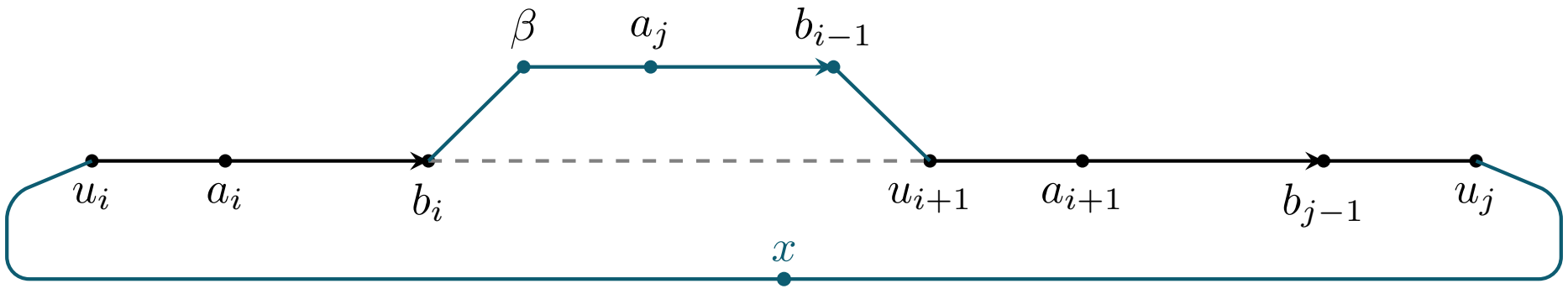

\needspace{5\baselineskip}
\begin{lemma}\label{lem:perm}
The permutation $\pi$ is the identity.
\end{lemma}
\begin{proof}
We first show that $\pi(i)\in\{i,i+1\}$ for every $i$. Suppose that
$j=\pi(i)\notin\{i,i+1\}$ for some $i$. By~\eqref{eq:perm}, the reverse label
of $a_{i+1}$ is $\pi^{-1}(i+1)\ne i$. Hence its rank $r$ in the order
$i+1,i+2,\ldots,i$ is at most $k-1$. The last two vertices of $b_{i+1}\back C u_{i+1}$
are $a_{i+1}$ and $u_{i+1}$. By equality in~\eqref{eq:runs}, their rank
intervals are $[r,r]$ and $[r,k]$, respectively. In particular, $u_{i+1}$
has the reverse label $i-1$ of rank $k-1$, so $b_{i-1}u_{i+1}\in E(G)$.

As $j\notin\{i,i+1\}$, $u_{i+1}$ is internal to $Q$. Deleting $b_i u_{i+1}$ from $Q$ leaves $u_i\forw C b_i$ and
$u_{i+1}\forw C u_j$. Choose $\beta\in\Gamma(b_i)=\Gamma(a_j)$. The path
\[
                    R=b_i\,\beta\,a_j\forw C b_{i-1}\,u_{i+1}
\]
has internal vertex set $V(L)\cup\{\beta\}$. Thus $R$ satisfies~\eqref{eq:join}
with $(z,z')=(b_i,u_{i+1})$ (Figure~\ref{fig:perm}). Adding $u_jxu_i$
gives a cycle on $V(C)\cup\{\beta,x\}$, longer than $C$.

Suppose now that $\pi(i)=i+1$ for some $i$. Since $\pi(i+1)\in\{i+1,i+2\}$
and $\pi$ is injective, $\pi(i+1)=i+2$. Inductively, $\pi(h)=h+1$ for every $h$.
Thus $I_{a_i}=\{i\}$ and $I_{b_i}=\{i+1\}$ by~\eqref{eq:perm}.
Let $w$ be the first vertex of $X_i$ on $C_i$ whose label $j$ differs from $i$,
and let $v$ be its predecessor in the order on $X_i$. Then $v$ has label $i$
and $v^+=w^-$. Choose $\beta\in\Gamma(v)\subseteq\Gamma(a_i)=\Gamma(b_{i-1})$
and $\beta'\in\Gamma(w)\subseteq\Gamma(a_j)$. By Lemma~\ref{lem:fan}, $\beta\ne\beta'$.
Since $j\ne i$, $Q=u_i\forw C u_j$ contains $u_i\forw C u_{i+1}$, with equality
if $j=i+1$. Deleting $v^+=w^-$ from $Q$ leaves
$u_i\forw C v$ and $w\forw C u_j$, which together cover $\X Q$. The path
\[
                  R=v\,\beta\,b_{i-1}\back C a_j\,\beta'\,w
\]
has internal vertex set $V(L)\cup\{\beta,\beta'\}$, so~\eqref{eq:join} holds
with $(z,z')=(v,w)$. Adding $u_jxu_i$ gives a cycle on
$(V(C)\setminus\{v^+\})\cup\{\beta,\beta',x\}$, longer than $C$.
\end{proof}

\begin{theoremproof}{thm:main}
Let $Y_0=\Gamma(x)$ and $Y_i=\Y{a_i\forw C b_i}\cup\Gamma(a_i)$ for
$1\le i\le k$. Then $T,Y_0,\ldots,Y_k$ partition $Y$. We have shown that
$|Y_0|=\delta-k$ and $N(v)=T\cup Y_0$ for every $v\in X_0$. To prove
that $G\in\mathcal G_k(n,\delta)$, it suffices to establish the following two claims.

\begin{claim}\label{cl:parts}
For each $1\le i\le k$, $|Y_i|=\delta-k$ and $N(v)=T\cup Y_i$ for every $v\in X_i$.
\end{claim}
\begin{claim}\label{cl:cover}
Every vertex of $X$ outside $C$ belongs to $D$.
\end{claim}

Indeed, by Claim~\ref{cl:cover}, $X_0,\ldots,X_k$ partition $X$.
Thus Claim~\ref{cl:parts} and the equality $N(v)=T\cup Y_0$ for $v\in X_0$
give $N(y)=X_i$ for each $y\in Y_i$, $0\le i\le k$. Since $|Y_i|=\delta-k>0$,
$k$-connectivity implies that $|X_i|\ge k$ for every $i$. Hence $G\in\mathcal G_k(n,\delta)$.
\end{theoremproof}

\begin{proof}[Proof of Claim~\ref{cl:parts}]
By Lemma~\ref{lem:perm} and~\eqref{eq:perm}, $I_{a_i}=I_{b_i}=\{i\}$ for
$1\le i\le k$. Thus both ends of $a_i\forw C b_i$ have only rank $1$.
Since every vertex of $C_i$ is labelled and $C_i$ has no descent, only
rank $1$ occurs on $a_i\forw C b_i$.
Equality in~\eqref{eq:runs} now gives the rank interval $[1,k]$ at the
last vertex $u_{i+1}$ of $C_i$, with every rank present. Thus
$B_y=\{1,\ldots,k\}$ for $y\in T$ and $B_y=\{i\}$ for $y\in\Y{a_i\forw C b_i}$.
Hence $N(a_i)=T\cup Y_i$ and $|Y_i|=d(a_i)-k=\delta-k$ by~\eqref{eq:tight}.

Fix $i\in\{1,\ldots,k\}$ and let $v\in X_i$. Since $I_v=\{i\}$ and
$\Gamma(v)\cap\Gamma(x)=\varnothing$, we have $\Gamma(v)\subseteq\Gamma(a_i)$. As $d(v)\ge\delta=d(a_i)$, it
suffices to show that $N(v)\subseteq T\cup Y_i$. Suppose that $v$ has
a neighbour $y\notin T\cup Y_i$. Then $y\in Y_j\cap V(C)$ for some
$j\notin\{0,i\}$, and $v\ne a_i$ since $B_y=\{j\}$. Both
$y^-$ and $y^+$ belong to $X_j$, so $yy^+$ lies on $L=a_j\forw C b_{i-1}$.
Also $a_i\forw C u_{i+1}$ lies on $Q=u_i\forw C u_j$ since $j\ne i$.

Since $v^+\in T\cup Y_i=N(a_i)$, we may delete $u_i a_i$ and $vv^+$ from
$Q$ and add $a_i v^+$. The resulting paths, the trivial path at $u_i$
and $v\back C a_i\,v^+\forw C u_j$, together cover $V(Q)$.
Deleting $yy^+$ from $L$ leaves $a_j\forw C y$ and $y^+\forw C b_{i-1}$.
Since $y^+\in X_j$ has label $j$ and $\delta>\ell$, choose
$\beta\in\Gamma(y^+)\subseteq\Gamma(a_j)$. We join the two subpaths
of $L$ by $y^+\beta a_j$ and use $u_i b_{i-1}\in E(C)$ and $yv\in E(G)$ to obtain
\[
             R=u_i\,b_{i-1}\back C y^+\,\beta\,a_j\forw C y\,v .
\]
Here $v^+\forw C u_j$ is trivial if $v^+=u_j$, as is $y^+\forw C b_{i-1}$
if $y^+=b_{i-1}$. The internal vertices of $R$ form $V(L)\cup\{\beta\}$,
so~\eqref{eq:join} holds with $(z,z')=(u_i,v)$. Adding $u_jxu_i$ gives
a cycle on $V(C)\cup\{\beta,x\}$, longer than $C$.
\end{proof}

\begin{proof}[Proof of Claim~\ref{cl:cover}]
Suppose that there exists $v\in X\setminus V(C\cup D)$. Then $|\Gamma(v)|\ge\delta-\ell
\ge n-\ell\ge |X_0|\ge k$. Since $v$ and $x$ lie in distinct components
of $G-V(C)$, $\Gamma(v)\cap\Gamma(x)=\varnothing$. By Lemma~\ref{lem:counts},
$v$ has at most one label. Hence the partition of $Y\setminus V(C)$ gives
$\Gamma(v)\subseteq\Gamma(a_i)$ for some $i$. Choose distinct $\beta,\beta'\in\Gamma(v)$.
As $|X_i|\ge2$, we may take $r,r'$ to be the first two vertices of $X_i$ on $C_i$.
By Claim~\ref{cl:parts}, $r\beta,r'\beta'\in E(G)$ since $\beta,\beta'\in Y_i$.
As $v,\beta,\beta'$ are distinct and lie outside $C$, replacing $rr^+r'$ on $C$
by $r\beta v\beta'r'$ gives a cycle of length $2\ell+2$, contrary to the choice of $C$.
\end{proof}

\paragraph*{Declaration on the use of generative AI.}
We used ChatGPT to help develop and refine the proofs, check the arguments
and calculations, revise the exposition and prepare the figures.

\end{document}